\documentclass[11pt]{amsart}
\usepackage[T1]{fontenc}
\usepackage{lmodern,microtype,mathrsfs,amssymb}
\usepackage[letterpaper,hmargin=1.12in,top=1.00in,bottom=1.03in]{geometry}
\usepackage[colorlinks=true,allcolors=black,pdftitle={Genus localization and geometric rigidity of pseudoholomorphic curves},pdfauthor={Zhe Zhang}]{hyperref}
\newtheorem{theorem}{Theorem}[section]
\newtheorem{proposition}[theorem]{Proposition}
\newtheorem{lemma}[theorem]{Lemma}
\newtheorem{corollary}[theorem]{Corollary}
\theoremstyle{definition}
\newtheorem{definition}[theorem]{Definition}
\theoremstyle{remark}
\newtheorem{remark}[theorem]{Remark}
\newtheorem*{theoremA}{Theorem A}
\newtheorem*{theoremB}{Theorem B}
\newtheorem*{theoremC}{Theorem C}
\newtheorem*{theoremD}{Theorem D}
\numberwithin{equation}{section}
\newcommand{\PD}{\operatorname{PD}}
\newcommand{\im}{\operatorname{Im}}

\newcommand{\tr}{\operatorname{tr}}
\newcommand{\II}{\mathrm{II}}
\newcommand{\BPS}{\mathrm{BPS}}
\newcommand{\D}{\mathscr D}
\newcommand{\Sg}{\mathfrak S}
\newcommand{\J}{\mathcal J}
\newcommand{\Pcone}{\mathcal P_J}
\newcommand{\Ac}{\mathcal A}
\newcommand{\Mass}{\mathcal M}
\title[Genus localization and geometric rigidity]{Genus localization and geometric rigidity of pseudoholomorphic curves}
\author{Zhe Zhang}
\address{School of Arts and Sciences, North China Institute of Aerospace Engineering, Langfang, Hebei 065099, China}
\email{zhangzhe@nciae.edu.cn}
\date{}
\begin{document}
\begin{abstract}
We establish two-sided homological bounds for the genus of closed connected simple pseudoholomorphic curves in compact almost Kähler manifolds. The upper bound is obtained from a relative almost holomorphic estimate for the secant displacement, while the lower bound arises from the curvature of the tautological dual line bundle over the projectivized tangent bundle. The width of the resulting genus interval admits a nonnegative decomposition controlling branching, self-intersections, and tangent angular energy. When this width is less than one, every simple representative of the given class is embedded, and its genus is uniquely determined. For primitive classes, the corresponding moduli space is compact in the smooth topology modulo reparametrization. We construct a canonical cohomology class on the product of the ambient manifold with itself, inducing a symmetric bilinear pairing on curve classes, and characterize its full-support positive null classes in terms of global parallel complex directions. As an application, we obtain two-sided bounds on the genera supporting nonzero BPS invariants of primitive Calabi--Yau classes in symplectic six-manifolds.
\end{abstract}
\maketitle

\section{Introduction}

In \cite{Zhang}, we obtained a quadratic upper bound on the genus of closed simple pseudoholomorphic curves in compact almost Hermitian manifolds by studying the displacement of two image points and the self-intersection of the domain diagonal. Here we derive upper and lower bounds in terms of the ambient geometry and the homology class of the curve, and study the rigidity that results when these bounds are close.

The secant construction rests on a relative form of almost holomorphicity. The displacement section $D$ near the diagonal of $X\times X$ satisfies
\begin{equation}\label{eq:intro-relative}
 |(\nabla D)^{0,1}|\leq M|D|.
\end{equation}
This relative estimate persists under division by holomorphic defining functions and under holomorphic modifications of the source. It bounds the negative terms in the angular curvature near the coincidence locus, and permits a local resolution of isolated residual zeros, including those on the diagonal at branch points. The argument is at a fixed geometric scale and requires no integrality assumption on the symplectic form.

The limiting secant line along the regular diagonal is the tangent line. This line extends across branch points and defines a pseudoholomorphic lift to the projectivized tangent bundle for a suitable almost complex structure. The curvature of the tautological dual line controls the variation of tangent directions, and its Chern number yields a complementary lower bound on the genus. The secant and tangent estimates thus involve a degree-four pairing on the product and a degree-two pairing on the target, respectively.

\subsection*{Genus localization}
Let $(X,\omega,J,g_X)$ be a connected compact almost Kähler manifold, with $g_X=\omega(\cdot,J\cdot)$. Let $u:(C,j)\to (X,J)$ be a nonconstant, closed, connected, simple pseudoholomorphic curve representing $A\in H_2(X;\mathbb Z)$. Write $h=g(C)$, and let $B(u)$ denote the total vanishing order of $du$. All cohomology pairings below are real unless otherwise specified.

Fix the ambient secant construction of Section~\ref{sec:secant}. An admissible secant compensation is a closed real two-form $\Gamma$ on $X\times X$ satisfying the pointwise curvature domination conditions in Definition~\ref{def:admissible}. Put $\gamma=[\Gamma]/(2\pi)$ and let $\iota:X\to X\times X$ be the diagonal embedding. The relevant pairings are
\begin{equation}\label{eq:intro-pairings}
 \begin{split}
 Q_\gamma(A,A')&=\tfrac12\langle\gamma^2,A\times A'+A'\times A\rangle,\\
 \ell_\gamma(A)&=\langle\iota^*\gamma,A\rangle.
 \end{split}
\end{equation}
Given a closed tangent curvature certificate $\beta$ on $X$ (Definition~\ref{def:tangent}), set
\begin{equation}\label{eq:intro-interval}
 L_\beta(A)=1-\tfrac12\beta(A),\qquad
 U_\gamma(A)=1+\tfrac12 Q_\gamma(A,A)-\ell_\gamma(A).
\end{equation}
Here and below $\beta(A)=\langle[\beta],A\rangle$. The tangent certificate can be chosen independently of the secant compensation; this independence is useful, in particular, for negative tangent curvature.

\begin{theoremA}
 For every such $u$,
 \begin{equation}\label{eq:intro-main}
 L_\beta(A)+\tfrac12 B(u)\ \leq\ h\ \leq\ U_\gamma(A)-\Sg(u).
 \end{equation}
 The nonnegative charge $\Sg(u)$ is half the sum of the local angular multiplicities of the isolated residual coincidences in $C\times C$. It satisfies
 \begin{equation}\label{eq:intro-sing}
 \Sg(u)\geq \sum_{p\in C}\frac{b_p(b_p+1)}2+
 \sum_{\{p,q\}\in\mathcal I(u)} w(p,q),
 \end{equation}
 where $\mathcal I(u)$ is the set of unordered distinct preimages of the same point and $w(p,q)=(b_p+1)(b_q+1)$ for distinct limiting tangent lines, and $w(p,q)=1$ otherwise.
\end{theoremA}

The possible genera therefore lie in $[L_\beta(A),U_\gamma(A)]\cap\mathbb Z_{\geq0}$, whether or not $A$ is primitive. Simplicity is essential for the upper bound: degree-two covers of a fixed rational curve may have arbitrarily large genus.

\subsection*{The defect and its equality case}
The width of the unrounded interval defines a homological defect
\begin{equation}\label{eq:intro-delta}
 \delta_A=2\big(U_\gamma(A)-L_\beta(A)\big)
 =Q_\gamma(A,A)-2\ell_\gamma(A)+\beta(A).
\end{equation}
Set $s_\gamma(u)=U_\gamma(A)-h-\Sg(u)$, the remaining secant contribution, and let $\D_\beta(u)=\beta(A)+2h-2-B(u)$, which for a fixed smooth tangent certificate is the integral of the compensated tangent curvature in Section~\ref{sec:tangent}.

\begin{theoremB}
 For every curve of Theorem A,
 \begin{equation}\label{eq:intro-defect}
 \delta_A=2s_\gamma(u)+2\Sg(u)+B(u)+\D_\beta(u),
 \end{equation}
 and all four terms on the right are nonnegative.
\end{theoremB}

The interval width thus bounds the singularity charges, the branch orders and the tangent defect simultaneously. Negative defect excludes simple representatives; if $0\leq\delta_A<2$, the genus is unique whenever a representative exists, and every simple representative is embedded.

At zero defect, the tangent lift is an integral surface of a complex line distribution determined by the chosen curvature representative $\Omega'$. For the natural curvature representative, the tangent line is parallel along the curve with respect to the Hermitian connection. A further consequence of small defect is compactness.

\begin{theoremC}
 If $0\leq\delta_A<2$, every sequence of simple curves in $A$ admits a subsequence converging smoothly, up to reparametrization, to a nonconstant pseudoholomorphic map. The limit is an unramified cover of an embedded simple curve. In particular, if $A$ is primitive, the moduli space of simple curves in $A$, with its unprescribed genus, is compact in the smooth topology modulo reparametrization.
\end{theoremC}

The proof uses Gromov compactness for tangent lifts and conservation of their tautological Chern number.

\subsection*{The homological quadratic structure}
We obtain a distinguished compensation class by minimizing the total compensated curvature trace and then the Hodge norm among the limiting classes of minimal trace. An elliptic estimate modulo the closed $\J$-anti-invariant forms gives existence of this normalized class $\gamma_X\in H^2(X\times X;\mathbb R)$; it is unique for the fixed geometric construction.

Use $Q_X=Q_{\gamma_X}$ and $\ell_X=\ell_{\gamma_X}$. The canonical class gives Theorems A--C with $U_X=U_{\gamma_X}$. For the natural tangent curvature the diagonal restriction provides a compatible choice of tangent class in the limiting sense. The corresponding tangent defect is the number $\D_{\rm nat}(u)=\ell_X(A)+2h-2-B(u)$, which is nonnegative and bounds the tangent angular energy. The homological defect in this case is simply
\begin{equation}\label{eq:intro-natural}
 \delta_A=Q_X(A,A)-\ell_X(A).
\end{equation}
The diagonal term is independent of the quadratic pairing in general. Both depend on the almost Kähler geometry and the choices of displacement and cutoff. In Section~\ref{sec:canonical} we also characterize the full-support positive null classes of $Q_X$ by global parallel complex directions.

\subsection*{An application in dimension six}
For a primitive Calabi--Yau class in a closed symplectic six-manifold, the identification of BPS invariants with signed embedded-curve counts at a structure in the residual set $\mathcal J_{\rm emb}^*(X,\omega)$ of Doan and Walpuski \cite{DWCount,Zinger,Pandharipande} gives the following consequence.
\begin{theoremD}
 Fix $J\in\mathcal J_{\rm emb}^*(X,\omega)$ and form its secant and tangent certificates as above. For a primitive class $A$ with $c_1(TX)[A]=0$ and $\omega(A)>0$,
 \[
 \BPS_{A,h}\ne0\quad\Longrightarrow\quad
 h\in [L_\beta(A),U_X(A)]\cap\mathbb Z_{\geq0}.
 \]
 In particular, when $0\leq\delta_A<2$, at most one BPS coefficient can be nonzero.
\end{theoremD}
Unlike the uniform area cutoff in \cite{Zhang}, this interval is class-dependent and can also exclude low genera. The minimization defining $\gamma_X$ concerns total curvature compensation rather than the upper endpoint for a given $A$.

\section{Secant angular curvature and isolated coincidences}\label{sec:secant}

\subsection{The ambient compensation}
Put $Y=X\times X$, $G=g_X\oplus g_X$, $\J=J\oplus J$, and $\Omega=p_1^*\omega+p_2^*\omega$. Fix the unique Hermitian connection $\nabla$ with zero mixed-type torsion on $(TX,J,g_X)$, the Chern connection (Gauduchon's connection with parameter $t=1$; see \cite{Gauduchon}). On an almost Kähler manifold it is given by
\[
 \nabla_a b=\nabla^{g_X}_a b-\tfrac12J(\nabla^{g_X}_aJ)b.
\]
In particular $\nabla J=\nabla g_X=0$, and $T(v,\bar w)=0$ for inputs of opposite complex types. The secant estimates alone work for any fixed Hermitian connection. Choose a smooth displacement $D(x,y)\in T_xX$ in a tubular neighborhood of the ambient diagonal, with zero set exactly that diagonal and first derivative $(v,w)\mapsto w-v$ on it. For definiteness we use the short affine exponential of $\nabla$, or the metric exponential when only the secant bound is required. A radial cutoff $\rho(|D|)$ is one on a smaller closed tube and zero near the outer boundary. These choices are fixed throughout. In formulas for $D$, the connection on $p_1^*TX$ is the pullback of $\nabla$.

For a nonvanishing section $s$ of a Hermitian vector bundle with unitary connection, let
\[
 \theta(s)=\frac{\im\langle s,\nabla s\rangle}{|s|^2},
 \qquad B_\pm(v)=\tfrac12(\nabla_v s\mp i\nabla_{Iv}s),
\]
where $I$ is the source complex structure and the pairing is conjugate-linear in its first entry. If $P$ and $P^\parallel$ are the orthogonal projections onto $(\mathbb Cs)^\perp$ and $\mathbb Cs$, respectively, take a smooth nondecreasing concave function $f$ with $f(0)=0$, linear near zero and equal to one for $t\geq1$. Thus $0\leq tf'(t)\leq f(t)\leq1$. Define $\theta_\epsilon(s)=f(t)\theta(s)$, $t=|s|^2/\epsilon^2$. The formula of \cite{Zhang} is
\begin{equation}\label{eq:radial}
 \begin{split}
 d\theta_\epsilon(s)(v,Iv)={}&\frac{2f(t)}{|s|^2}
     (|PB_+|^2-|PB_-|^2)\\
 &+\frac{2tf'(t)}{|s|^2}(|P^\parallel B_+|^2-|P^\parallel B_-|^2)
   +f(t)r_s(v),\\
 r_s(v)={}&\frac{\im\langle s,R(v,Iv)s\rangle}{|s|^2}.
 \end{split}
\end{equation}
Indeed, differentiating the angular form of $s/|s|$ gives the first (orthogonal) term with $f=1$ and the curvature term; the derivative of $f$ gives the parallel term. This also proves the formula for the regularization at weakly differentiable sections by approximation, as used below.

On the inner tube, $B_-^D=0$ on the diagonal. Smoothness gives $|B_-^D(v)|\leq M|D||v|_G$. Define $N_D(v)=2|B_-^D(v)|^2/|D|^2$. Set $a=\rho\theta(D)$ off the diagonal, extended by zero where the cutoff vanishes.

\begin{definition}\label{def:admissible}
 A smooth closed real two-form $\Gamma$ on $Y$ is \emph{admissible} if on the punctured inner tube
 \begin{equation}\label{eq:admissible}
 \Gamma(v,\J v)\geq N_D(v)+(-r_D(v))_+,
 \end{equation}
 and elsewhere off the diagonal $(\Gamma+da)(v,\J v)\geq0$. Here $s_+=\max(0,s)$ for a real number $s$. At the boundary of the inner tube both conditions are imposed by continuity. Denote the set of these forms by $\Ac$.
\end{definition}

This is a signed curvature compensation; in particular the stronger domination by $N_D+\|R(v,\J v)\|$ also suffices. All conditions are convex and are inequalities on complex lines. The relative estimate and compactness make their right-hand sides bounded on unit vectors, so $K\Omega\in\Ac$ for all sufficiently large $K$. For sufficiently small $\epsilon>0$ the smooth form
\begin{equation}\label{eq:ambient-pos}
 \Theta_{\Gamma,\epsilon}=\frac{1}{2\pi}\big(\Gamma+d(\rho\theta_\epsilon(D))\big)
\end{equation}
is nonnegative on every complex line and represents $\gamma$. In the inner tube this follows from \eqref{eq:radial}, which more precisely gives
\begin{equation}\label{eq:coercive}
 \begin{split}
 (\Gamma+d\theta_\epsilon(D))(v,\J v)\geq{}&
 \frac{2}{|D|^2}\big(f|PB_+|^2+tf'|P^\parallel B_+|^2\big)\\
 &+(1-f)N_D+f(r_D)_++(1-f)(-r_D)_+ .
 \end{split}
\end{equation}
The cutoff is unregularized outside the inner tube when $\epsilon$ is sufficiently small. On a complex two-plane the square of a real two-form nonnegative on complex lines is nonnegative in the complex orientation. To see this, add a small positive Hermitian form; the resulting form is taming and its top exterior power has positive complex orientation. Alternatively, the square is twice the Hermitian determinant plus a nonnegative contribution from the anti-invariant part. We use the latter observation also when comparing two Hermitian lower bounds.

\subsection{A local resolution lemma}
Isolated zeros of a section satisfying the relative inequality can be resolved by point blow-ups of the complex source surface.

\begin{lemma}\label{lem:leading}
 Let $s$ be a continuous section of a smooth Hermitian bundle over a ball in $\mathbb C^2$ with a smooth unitary connection. Assume that the distributional derivative $(\nabla s)^{0,1}$ is represented by a locally integrable form satisfying $|(\nabla s)^{0,1}|\leq M|s|$ almost everywhere, and that $0$ is an isolated zero. For any fixed $0<\alpha<1$, in a smooth frame there is an integer $m\geq1$ and a nonzero homogeneous holomorphic vector polynomial $P_m$ such that
 \begin{equation}\label{eq:jet}
 s(z)=P_m(z)+O(|z|^{m+\alpha}).
 \end{equation}
 Moreover $s\in W^{1,p}_{\rm loc}$ for every finite $p$.
\end{lemma}
\begin{proof}
 In a smooth frame the distributional derivative $\bar\partial s$ is represented by a locally bounded function with $|\bar\partial s|\leq C|s|$ almost everywhere. Local first-order elliptic estimates for $\bar\partial$ give $W^{1,p}$ for all finite $p$; Sobolev embedding gives the initial estimate $s=O(|z|^\alpha)$. Here the operator on vector functions is overdetermined elliptic, since its symbol on a nonzero real covector is injective.

 Suppose inductively $s=O(|z|^{k+\alpha})$. Then $\bar\partial s=O(|z|^{k+\alpha})$. Apply the fundamental solution for the scalar Laplacian followed by $\bar\partial^*$ to the equation for a compactly supported cutoff of $s$. The resulting first-order inverse has kernel $K$ satisfying $|\nabla^j K(z)|\leq C_j|z|^{-3-j}$ in real dimension four. The Taylor expansion of its convolution at zero through degree $k+1$ has remainder $O(|z|^{k+1+\alpha})$: for $|z|=r$, split the integral into $|y|\leq2r$ and $|y|>2r$. On the near region both the convolution and the subtracted Taylor terms have size $O(r^{k+1+\alpha})$ by scaling. On the far region the Taylor remainder is bounded by a constant times
 \[
 r^{k+2}\int_{2r}^1 t^{\alpha-2}\,dt=O(r^{k+1+\alpha}).
 \]
 Terms supported away from zero are smooth. The previous vanishing estimate removes all terms of degree at most $k$. Rescaling the equation distributionally shows that the homogeneous term of degree $k+1$ is holomorphic. If this term vanishes, repeat the argument.

 To exclude infinite-order vanishing, use the local coordinates $(z,t)\mapsto(z,zt)$ off $z=0$, Sobolev slicing on compact subsets of the chart gives $W^{1,p}_{\rm loc}$ restrictions to almost all complex lines through zero. Fubini's theorem gives the one-variable relative Cauchy--Riemann inequality on almost every such punctured disc. Continuity and boundedness extend the inequality weakly over zero (the error of a cutoff supported on an annulus of radius $r$ is $O(r)$). On such a disc write $\bar\partial s=A s$ with $A$ a bounded matrix function, taking $A=(\bar\partial s)s^*/|s|^2$ where $s\ne0$. On a sufficiently small disc the Cauchy transform solves $\bar\partial G=AG$, $G=I+\mathcal C(AG)$, by a contraction on bounded matrices. The solution is continuous, close to the identity, invertible and belongs locally to $W^{1,p}$ for finite $p$. Then $G^{-1}s$ is holomorphic. An isolated zero cannot have infinite order on this line. This is the one-variable similarity principle (cf.\ \cite[\S2.3]{MS}); the matrix argument above also supplies the required weak-regularity version. This proves \eqref{eq:jet}.
\end{proof}

Let $\pi:\widetilde V\to V$ be the complex blow-up of a ball about the zero, with exceptional curve $E$. Write $e_E$ for the canonical section of $\mathcal O(E)$ and give this line bundle the tautological metric induced by the identification of the blow-up with a neighborhood of the zero section of $\mathcal O_{\mathbb{CP}^1}(-1)$. If $R_E=iF_E$ is its curvature, $F_E$ is the pullback of $2\pi$ times the normalized positive Fubini--Study form and $[F_E]=-2\pi c_1(\mathcal O(E))$. In particular $F_E\geq0$ on complex lines. The tautological metric gives $|e_E|=|\pi^*(z_1,z_2)|$ in the original Euclidean coordinates $(z_1,z_2)$. In the chart $(z,t)$ of the blow-up, $e_E$ has local defining function $z$. The strict transform
\begin{equation}\label{eq:strict}
 s'=\pi^*s/e_E^m
\end{equation}
is a continuous section of $\pi^*\mathcal E\otimes\mathcal O(-mE)$, with value $P_m(1,t)$ in the corresponding frame on $E$. Its zero set on $E$ is finite, because $P_m$ is not identically zero. Off $E$ its covariant $(0,1)$ derivative divided by its norm is exactly the pullback of the original relative error in the chosen direction. This estimate extends across $E$ in the distributional sense: test against a cutoff that is zero in a normal tube of radius $r$ and one outside a tube of radius $2r$; the error is $O(r)$ because $s'$ is bounded and $E$ has real codimension two. The distributional derivative of $s'$ is thus represented by a locally bounded form satisfying the relative inequality almost everywhere. The first elliptic step of Lemma~\ref{lem:leading} gives $s'\in W^{1,p}_{\rm loc}$ for every finite $p$. Consequently all its isolated residual zeros satisfy the same lemma.

\begin{lemma}\label{lem:resolution}
 Suppose additionally that a smooth closed real two-form $G_0$ compensates the negative angular terms of $s$ on a neighborhood of the isolated zero, in the sense of the inner-tube inequality \eqref{eq:admissible} with $D$ replaced by $s$, almost everywhere. Then finitely many successive point blow-ups of the residual zeros produce a continuous nowhere-zero strict transform over a smaller closed ball. If $m_i$ is the order removed at the $i$th center, the local compensated angular mass is
 \begin{equation}\label{eq:charge}
 \mathfrak m(s,0)=\sum_i m_i^2\ \in\mathbb Z_{>0}.
 \end{equation}
 More precisely, on shrinking balls $V_r$ with no zero on the boundary, using a radial scale small enough to agree with the unregularized angular form there,
 \[
 \lim_{r\to0}\frac{1}{4\pi^2}\int_{V_r}(G_0+d\theta_\epsilon(s))^2=\mathfrak m(s,0).
 \]
\end{lemma}
\begin{proof}
 The angular mass on a fixed closed ball is finite and independent of the sufficiently small regularization scale. To justify the operations for weak sections, choose $p>4$. For fixed $\epsilon$, the coefficient $f(|s|^2/\epsilon^2)/|s|^2$ extends smoothly across $s=0$ because $f$ is linear near zero. The regularized angular form is thus a smooth coefficient in $s$ times its first covariant derivative. The Sobolev chain and product rules (or the smooth approximation described next) give $\theta_\epsilon(s)\in L^p$ and $d\theta_\epsilon(s)\in L^{p/2}$ for $s\in C^0\cap W^{1,p}$. Smooth approximations in $W^{1,p}$ converge uniformly and give convergence of these forms in the stated norms. Products of two exterior derivatives converge in $L^1$. The same justification applies to $\theta(s)$ on collars where $s$ is nonzero. In particular Stokes' theorem for the regularizations, and its version with a smooth compactly supported correction, follow by this approximation. For a compactly supported exact correction, extend its primitive by zero across the collar and use local de Rham smoothing; the primitive and its exterior derivative converge in $L^p$ and $L^{p/2}$, respectively. This proves the required integration by parts also when the unmodified form is only weakly differentiable. In what follows all square pairings have this meaning.

 On blowing up an order-$m$ zero, use the compensated form
 \[
 G'_0=\pi^*G_0+mF_E.
 \]
 Away from $E$ and the zero sets, the relative error and normalized curvature of the strict transform satisfy
\[
 N_{s'}(v)=N_s(d\pi v),\qquad
 r_{s'}(v)=r_s(d\pi v)-mF_E(v,Iv).
\]
Since $mF_E(v,Iv)\geq0$, the inequality $(a+b)_+\leq a_++b_+$ yields
\begin{align*}
 N_{s'}(v)+(-r_{s'}(v))_+
 &\leq N_s(d\pi v)+(-r_s(d\pi v))_++mF_E(v,Iv)\\
 &\leq G'_0(v,Iv).
\end{align*}
The compensation inequality is therefore preserved, and \eqref{eq:radial} gives nonnegativity of the new regularized two-form on complex lines. Both assertions persist under iteration and hold almost everywhere, since the exceptional sets have measure zero.

 On a boundary collar,
 \[
 \theta(s')=\pi^*\theta(s)-m\theta(e_E),\qquad d\theta(e_E)=F_E.
 \]
 Let $\chi$ be zero near $E$ and one on the outer collar. The closed compactly supported form $T_E=F_E-d(\chi\theta(e_E))$ represents $-2\pi\PD[E]$ relative to the boundary, so
 \[
 \int_{\widetilde V}T_E^2=-4\pi^2
 \]
 by the exceptional self-intersection $E^2=-1$. This is the ordinary Thom-class computation (see \cite{BottTu}); the sign also follows from $\int_E F_E=2\pi$. To compare square pairings without requiring any pullback regularity at $E$, take a smooth primitive of $G_0$ on the ball and add $\theta_\epsilon(s)$ to obtain a primitive $a_0$ of the old compensated form. Extend the pullback of $a_0$ from the outer collar by a cutoff to a one-form $a_{\rm ref}$ which is zero near $E$. Its exterior derivative has the same square integral as the old form: on the base ball, the corresponding cutoff primitive differs from $a_0$ by a compactly supported one-form, whose exterior derivative does not change the square integral by integration by parts; on the collar the blow-up is a diffeomorphism. No boundary trace of the weak angular derivative is required. The new compensated form differs from $da_{\rm ref}+mT_E$ by the differential of a one-form vanishing near the boundary, by the collar identity above. All its square pairings with such exact corrections vanish by integration by parts. The mixed term with $da_{\rm ref}$ also vanishes because $T_E$ has compact support. Hence
 \begin{equation}\label{eq:decrease}
 \int_{\widetilde V}(G'_0+d\theta_{\epsilon'}(s'))^2
 =\int_V(G_0+d\theta_\epsilon(s))^2-4\pi^2m^2.
 \end{equation}
 Here and in the iteration the radial scales are chosen to agree with the unregularized forms on the relevant collars. This calculation may also be made on smaller balls surrounding each remaining zero and glued to the unchanged form outside. The weak pairings used in the calculation are justified by the preceding $L^{p/2}$ approximation and the fact that all exact corrections vanish on a boundary collar.

 Each step consumes at least $4\pi^2$ of a fixed finite nonnegative square integral. At every stage there are only finitely many residual zeros, and any remaining zero permits another blow-up. Therefore the process terminates. After the final step the unregularized angular curvature of the nowhere-zero section is $L^{p/2}$ and its compensated square is integrable. Restrict the calculation to preimages of shrinking balls about the original zero. These sets shrink to a finite union of exceptional curves, which has four-dimensional measure zero. The integral on the fully resolved space tends to zero. Summing \eqref{eq:decrease} proves \eqref{eq:charge}.
\end{proof}

\begin{remark}\label{rem:intrinsic-charge}
 The compensation hypothesis of Lemma~\ref{lem:resolution} is always available locally under the relative inequality: in a relatively compact coordinate ball, $N_s$ is bounded on unit vectors, as is the normalized curvature term, so a sufficiently large multiple of the Euclidean Kähler form is a compensation.

 The charge does not depend on the shrinking neighborhoods, the radial scales, or the compensation. Indeed, fix a finite resolution $\Pi$ over a ball containing the isolated zero. For every sufficiently small smoothly bounded neighborhood $U$ of the zero, with no zero on its boundary, the same collar argument as in \eqref{eq:decrease} applies to $U$ and its inverse images. The primitive of $G_0$ on the containing ball restricts to $U$. Choose all regularization scales small enough to be unregularized on the relevant collars. If $\Phi_{\rm res}$ is the unregularized compensated form on the final, nowhere-zero transform, iteration gives
 \[
 \int_U(G_0+d\theta_\epsilon(s))^2
 =4\pi^2\sum_i m_i^2+\int_{\Pi^{-1}(U)}\Phi_{\rm res}^2.
 \]
 The final square is integrable. As the neighborhoods shrink to the zero, their inverse images lie in arbitrarily small neighborhoods of the compact exceptional set, which has four-dimensional measure zero. The last integral tends to zero by absolute continuity of integration. The orders $m_i$ are defined by the section and its successive strict transforms, not by the compensation. The same finite resolution is valid for any other local compensation, with the corresponding pulled-back and divisor-corrected forms. The identity therefore gives the same charge for all such choices (and for any order of resolving the finitely many distinct centers).

 Changing a local defining function by a holomorphic unit, or a smooth frame by an invertible smooth matrix, does not change any order: the leading polynomial is multiplied by an invertible constant matrix, and the argument repeats after pulling back the unit or matrix to each blow-up chart. Holomorphic coordinate changes identify the successive point blow-ups. For the displacement construction, two choices $D,\widetilde D$ with the same diagonal first jet satisfy $\widetilde D-D=O(|D|^2)$. After pullback to a curve product, and division by a diagonal defining function $h_\Delta$ if required, the two local sections satisfy $|\widetilde s-s|\leq C|s|^2$ (in the divided case the stronger bound is $C|h_\Delta||s|^2$). They have the same leading term at the zero. At a subsequent stage, write $\Pi^*s=a s_{\rm tr}$ and $\Pi^*\widetilde s=a\widetilde s_{\rm tr}$ in a chart, where $a$ is the common product of removed local divisor factors. Then
 \[
 |\widetilde s_{\rm tr}-s_{\rm tr}|\leq C|a|\,|s_{\rm tr}|^2.
 \]
 This extends over the exceptional set by continuity. In particular the new leading terms, and the residual zero sets on the next exceptional curve, agree. Induction gives identical removed orders and hence identical charges. Thus the local charge of a residual coincidence is unchanged by replacing the displacement within its diagonal first-jet class. This charge is defined in arbitrary target dimension, independently of the availability of a scalar intersection number for two curves in the target.
\end{remark}

\subsection{The domain diagonal and the singularity bound}
Let $F=u\times u:C\times C\to Y$, let $\Delta\subset C\times C$ denote the domain diagonal, and let $I=j\oplus j$. The finite set of residual coincidences is
\[
 Z_u=\{(p,p):du_p=0\}\ \cup\ \{(p,q):p\ne q,\ u(p)=u(q)\}.
\]
Finiteness for simple curves and the local branch expansions follow from the local structure of pseudoholomorphic curves and the somewhere-injective factorization theorem; see \cite{MW}, \cite[\S\S2.4--2.5]{MS}, and \cite[Appendices A--B]{Wendl}. In particular, a simple curve is injective on a sufficiently small source neighborhood of each critical point (local injectivity as a map, not immersion at the critical point); this excludes off-diagonal coincidences accumulating at a branch point. The critical points and all remaining unordered double-point pairs are finite on the compact domain. Near a point of $Z_u\cap\Delta$, use a local defining function $h_\Delta=w-z$ in common holomorphic coordinates and set $s=F^*D/h_\Delta$. Near an off-diagonal coincidence use $s=F^*D$. In the first case
\begin{equation}\label{eq:division}
 (\nabla s)^{0,1}=h_\Delta^{-1}(\nabla F^*D)^{0,1},\qquad
 |(\nabla s)^{0,1}(v)|\leq M|s||dF(v)|_G.
\end{equation}
The quotient extends continuously over $\Delta$: in polar coordinates $w=z+r e^{i\vartheta}$, smooth Taylor expansion gives
\[
 F^*D(z,w)=r e^{i\vartheta}a(z)+r^2 b(z,r,\vartheta),
 \qquad a(z)=du_z(\partial_x),
\]
with $b$ smooth in the displayed polar coordinates. The quotient is locally Lipschitz, since the remainder after division is $r$ times a smooth function of $(z,r,\vartheta)$. In particular its weak derivative has no singular part on $\Delta$, and its only zeros near the diagonal are the stated branch points. In a chart meeting $\Delta$, \eqref{eq:admissible} pulls back exactly to the compensation for the quotient, since the relative error and the normalized curvature $r_s$ are unchanged by multiplication by a nonvanishing holomorphic scalar. This holds away from the zero locus, which has measure zero.

Use Lemma~\ref{lem:resolution} to define $\mathfrak m_a$ at each $a\in Z_u$ and set
\begin{equation}\label{eq:S}
 \Sg(u)=\tfrac12\sum_{a\in Z_u}\mathfrak m_a .
\end{equation}
The factor $1/2$ accounts for the two orders of a pair. At an off-diagonal coincidence, $\mathfrak m_a\geq1$. If the two limiting tangent lines are distinct, the weights improve to $\mathfrak m_{(p,q)}=(b_p+1)(b_q+1)$. Indeed, put $k=b_p+1$, $l=b_q+1$ and dilate the parameter balls by $(z,w)\mapsto(r^{1/k}z,r^{1/l}w)$. The rescaled displacement tends in $C^2$ on the boundary sphere to $-vz^k+v'w^l$, where $v,v'$ are complex independent. Its normalized angular form has Hopf flux $4\pi^2 kl$, the degree of $(z,w)\mapsto(z^k,w^l)$ times the unit Hopf flux. The connection and compensation terms pulled back by the dilation tend to zero on the boundary. This is the local calculation of \cite{Zhang}. The mass calculated by Lemma~\ref{lem:resolution} has the same limit by Stokes on these shrinking neighborhoods.

At a branch point $p$ of order $b=b_p\geq1$, the leading homogeneous term of the quotient is
\begin{equation}\label{eq:branch-leading}
 a\,\frac{w^{b+1}-z^{b+1}}{w-z},\qquad a\ne0.
\end{equation}
The remainder has higher order uniformly up to the diagonal: subtract the leading Taylor term of the displacement, which vanishes on $w=z$, then use the first-derivative remainder estimate along the segment joining $w$ to $z$. The first blow-up removes order $b$ and leaves at least $b$ distinct zeros on its exceptional curve, corresponding to the $(b+1)$st roots of unity other than one. Each costs at least one further unit of angular multiplicity. Thus $\mathfrak m_{(p,p)}\geq b^2+b$. This proves \eqref{eq:intro-sing}. In particular every branch point uses at least one unit of $\Sg(u)$, as does every unordered pair of distinct preimages with the same image.

In disjoint charts about $Z_u$, use regularizations of $s$ and on the punctured product replace $F^*a$ by $d\arg h_\Delta+\theta_\epsilon(s)$ at a diagonal chart, or by $\theta_\epsilon(s)$ at an off-diagonal chart. The scales are small enough that the replacements agree on boundary collars. Keep $F^*a$ elsewhere. Denote the resulting one-form on the complement of $\Delta$ by $\alpha$. The form $d\alpha+F^*\Gamma$ is nonnegative on complex lines, by \eqref{eq:radial}, \eqref{eq:admissible} and \eqref{eq:division}. Its square is nonnegative.

To compute the diagonal contribution, equip $\mathcal O(\Delta)$ with a smooth Hermitian metric and its Chern connection, and let $h$ be its defining section. Then $\alpha-\theta(h)$ extends across $\Delta$ as a global $L^p$ one-form with distributional exterior derivative in $L^{p/2}$ for every finite $p$ as above: the possible phase singularity $d\arg h_\Delta$ cancels, and the Lipschitz quotient and its regularization leave no singular measure on $\Delta$. The curvature of $\mathcal O(\Delta)$, in our real angular convention, represents $-2\pi\PD[\Delta]$. Consequently the extended $d\alpha+F^*\Gamma$ represents $F^*[\Gamma]-2\pi\PD[\Delta]$. For $p>4$, apply the de Rham smoothing and integration-by-parts argument in Lemma~\ref{lem:resolution}, with the smooth curvature of $\mathcal O(\Delta)$ and $F^*\Gamma$ kept fixed. The smooth approximating squares converge in $L^1$, and their integrals are the cohomological square pairing. This is also the circle-bundle Stokes calculation in \cite{Zhang}: the diagonal angular residue is $2\pi$, and the normal line to $\Delta$ is $TC$. Its self-intersection is the Euler number $\chi(C)$ (cf.\ \cite{BottTu}). We obtain
\begin{equation}\label{eq:global-square}
 \frac{1}{4\pi^2}\int_{C\times C}(d\alpha+F^*\Gamma)^2
 =Q_\gamma(A,A)-2\ell_\gamma(A)+\chi(C).
\end{equation}

Choose disjoint shrinking balls about $Z_u$ and, for each ball, choose the regularization scale so that its boundary values are unregularized. By Lemma~\ref{lem:resolution}, each local square integral tends to $4\pi^2\mathfrak m_a$. The total integral \eqref{eq:global-square} is independent of the scales, and the square is nonnegative off the balls. Hence

\begin{theorem}\label{thm:upper}
 For any admissible $\Gamma$ and every closed connected simple curve of class $A$,
 \begin{equation}\label{eq:upper}
 h+\Sg(u)\leq1+\tfrac12Q_\gamma(A,A)-\ell_\gamma(A)=U_\gamma(A).
 \end{equation}
\end{theorem}
The same inequality holds for any limit of normalized admissible cohomology classes, since the right-hand side is continuous in the class and the local charges are independent of the compensation by Remark~\ref{rem:intrinsic-charge}. For $\Gamma=K\Omega$ with $K$ sufficiently large that $K\Omega\in\Ac$, the right-hand side is $(K\omega(A)/(2\pi)-1)^2$, an area bound of the form in \cite{Zhang}, with the additional residual-coincidence estimates above. The admissible range of $K$ in the present construction may differ from that in \cite{Zhang}.

\section{Tangent angular curvature and genus localization}\label{sec:tangent}

\subsection{The tangent lift}
Let $Z=\mathbb P_J(TX)$ with projection $\pi:Z\to X$, and write $\mathcal S\subset\pi^*TX$ for the tautological complex line. Use the Chern connection fixed in Section~\ref{sec:secant}, with vanishing mixed-type torsion. Its horizontal splitting defines an almost complex structure $\widehat J$ on $Z$, using $J$ horizontally and the standard projective complex structure vertically. The complex distribution
\[
 \mathcal C_{(x,L)}=(d\pi)^{-1}L\subset T_{(x,L)}Z
\]
has complex rank $\dim_\mathbb C X$. The use of a directed projectivized tangent bundle is related to the classical projectivized jet constructions in complex geometry \cite{Demailly,Kobayashi}.

\begin{lemma}\label{lem:lift}
 The tangent lift $\widehat u=(u,[du(TC)])$ of any nonconstant pseudoholomorphic curve extends smoothly across the branch points. It is $\widehat J$-holomorphic and directed by $\mathcal C$. If $\Omega_0$ is the Chern curvature representative of $c_1(\mathcal S^*)$ obtained from the Hermitian connection, then
 \begin{equation}\label{eq:chern}
 \int_C\widehat u^*\Omega_0=2h-2-B(u).
 \end{equation}
\end{lemma}
\begin{proof}
 In a holomorphic source coordinate, complexify the covariant derivative. Since the mixed torsion vanishes,
 \[
 \nabla_{\bar z}u_z-\nabla_z u_{\bar z}=T(u_{\bar z},u_z)=0.
 \]
 The two terms belong to opposite complex types, so each vanishes. The $(0,1)$ part of the pullback connection is a holomorphic structure on a complex bundle over the Riemann surface. The derivative $du^{1,0}$ is holomorphic in this structure. Removing its zero divisor yields a smooth saturated complex line. The equation for its $(0,1)$ derivative, together with the base equation, is precisely the lift equation for the horizontal-splitting almost complex structure; it extends over the removed zeros. Moreover
 \[
 \widehat u^*\mathcal S\cong TC\otimes\mathcal O(B_u).
 \]
 Taking its dual Chern number proves \eqref{eq:chern}. This argument does not require simplicity.
\end{proof}

The form $\Omega_0$ restricts to the normalized positive Fubini--Study form on the projective fibers. By vertical positivity and compactness, $\kappa\pi^*\omega+\Omega_0$ is a closed taming form for $\widehat J$ when $\kappa$ is sufficiently large.

At a point of $Z$, write a directed tangent vector as $(\xi,\eta)$ using the horizontal and vertical splitting, with $\xi\in L$. More generally fix any closed representative $\Omega'\in c_1(\mathcal S^*)$ whose vertical Hermitian block $M$ is positive definite. The Hermitian block decomposition and completion of the square give smooth tensors $W$ and $q$ such that
\begin{equation}\label{eq:schur}
 \Omega'((\xi,\eta),\widehat J(\xi,\eta))
 =|\eta-W\xi|_M^2-q(x,L)|\xi|^2.
\end{equation}
Here $W:L\to T^{\rm vert}_{(x,L)}Z$ is complex linear. Indeed, with horizontal block $H$, mixed block $B_0$ and vertical block $M$, $W=-M^{-1}B_0$ and $-q$ is the scalar restriction of $H-B_0^*M^{-1}B_0$ to $L$. For $\Omega_0$, the mixed block is zero, $W=0$, and $-q_0$ is the normalized Hermitian curvature of the connection in the direction $L$. This is the usual tautological curvature decomposition, cf. \cite{Kobayashi,FengLiuWan}.

\begin{definition}\label{def:tangent}
 A tangent curvature certificate for $\Omega'$ is a closed real two-form $\beta$ on $X$ such that $b_\beta(x,L):=\beta(e,Je)\geq q(x,L)$ for every unit $e\in L$. Equivalently, $\Omega'+\pi^*\beta$ is nonnegative on the directed complex lines of $\mathcal C$.
\end{definition}
Such forms exist, for example $K'\omega$ for sufficiently large $K'$. They need not themselves be nonnegative on all complex lines. This permits a lower genus bound reflecting negative ambient curvature.

\begin{theorem}\label{thm:lower}
 For any nonconstant closed pseudoholomorphic curve and tangent certificate,
 \begin{equation}\label{eq:tang-defect}
 \begin{split}
 \D_\beta(u)&:=\int_C\widehat u^*(\Omega'+\pi^*\beta)\\
 &=\int_C|\eta-W\xi|_M^2\,dA_C+\int_C(b_\beta-q)(\widehat u)\,u^*\omega\\
 &=\beta(A)+2h-2-B(u)\geq0 .
 \end{split}
 \end{equation}
 In particular $h\geq L_\beta(A)+\tfrac12 B(u)$.
\end{theorem}
\begin{proof}
 Use a smooth conformal metric on $C$ and write $(\xi,\eta)=d\widehat u(e)$ for a conformal unit vector $e$. The integrals are independent of the choice of metric. The first equality follows from \eqref{eq:schur} and $|\xi|^2dA_C=u^*\omega$. Each integral is nonnegative. The last equality is \eqref{eq:chern} and the cohomology of $\Omega'$. Rearrange it to obtain the bound.
\end{proof}

\subsection{The diagonal certificate and the common defect}
Away from the ambient diagonal the secant line is $(x,[D(x,y)])$; on the regular domain diagonal its limit is the tangent line. The curvature of the tautological dual line is $d\theta/(2\pi)$ in the corresponding nonvanishing local sections. In particular, any admissible $\Gamma$ gives a natural tangent certificate
\begin{equation}\label{eq:diag-certificate}
 \beta_\Gamma=\frac{\iota^*\Gamma}{2\pi},\qquad
 \beta_\Gamma(e,Je)\geq\max\{0,q_0(x,L)\}
\end{equation}
for $\Omega_0$ and each unit vector $e\in L\subset T_xX$. To see this, let $y\to x$ with $D(x,y)/|D(x,y)|\to e$ and let the product vector tend to $(e,e)$. The curvature term $r_D$ tends to $\im\langle e,R^\nabla(e,Je)e\rangle=-2\pi q_0(x,L)$. Inequality \eqref{eq:admissible}, with the nonnegative term $N_D$ omitted, gives \eqref{eq:diag-certificate} in the limit.

Theorems~\ref{thm:upper} and \ref{thm:lower} give Theorem A. With $s_\gamma=U_\gamma-h-\Sg$, the identities
\[
 2s_\gamma+2\Sg=2U_\gamma-2h,\qquad
 B+\D_\beta=\beta(A)+2h-2
\]
give Theorem B and \eqref{eq:intro-delta}. The identity holds for any limiting admissible cohomology class $\gamma$ and any fixed smooth tangent certificate. For the natural tangent choice at a limiting class, use the numerical definition
\begin{equation}\label{eq:natural-defect}
 \D_{\rm nat}(u):=\ell_\gamma(A)+2h-2-B(u).
\end{equation}
Indeed, take admissible classes $[\Gamma_j]/(2\pi)\to\gamma$ and apply \eqref{eq:tang-defect} with $\Omega'=\Omega_0$ and $\beta_{\Gamma_j}$. The angular energy $\int_C|\eta|_M^2\,dA_C$ does not depend on $j$. Passing to the limit gives
\begin{align*}
 \ell_\gamma(A)&\geq \int_C q_0(\widehat u)\,u^*\omega,\\
 \D_{\rm nat}(u)&=\int_C|\eta|_M^2\,dA_C+\ell_\gamma(A)-\int_C q_0(\widehat u)\,u^*\omega
 \ \geq\ \int_C|\eta|_M^2\,dA_C\geq0.
\end{align*}
These inequalities hold also for multiple covers. For the natural limiting class, Theorem B uses $\ell_\gamma(A)$ in place of $\beta(A)$ and the numerical defect $\D_{\rm nat}(u)$ in place of $\D_\beta(u)$.

For $\delta_A\geq0$ the genus interval contains at most $\lfloor\delta_A/2\rfloor+1$ nonnegative integers; if it contains none, there is no simple representative.

Since pseudoholomorphic curves in an almost Kähler manifold are calibrated and hence minimal, the Gauss equation and branched Gauss--Bonnet formula give
\[
 \int_{C_{\rm reg}}|\II|^2\,dA+4\pi B(u)
 =2\int_{C_{\rm reg}}\operatorname{Sec}_X(TC)\,dA-4\pi\chi(C).
\]
Together with \eqref{eq:upper}, this bounds the total curvature in terms of the class $A$, with the singularity correction $-8\pi\Sg(u)$.

\section{Rigidity and compactness}\label{sec:rigidity}

\subsection{Small and zero defect}
The combination of the two curvature estimates yields the sharper inequality
\begin{equation}\label{eq:integer-budget}
 \delta_A\geq \sum_p b_p(b_p+2)+2\sum_{\{p,q\}\in\mathcal I(u)}w(p,q)+\D_\beta(u).
\end{equation}
Here the additional $B$ comes from the tangent Chern number. The positive weight for tangential coincidences is needed to infer embeddedness.

\begin{corollary}\label{cor:small}
 If $\delta_A<0$, there is no simple representative. If $0\leq\delta_A<2$, all simple representatives are embedded and their genera agree. If $\delta_A=0$, their tangent lifts obey the equation
 \begin{equation}\label{eq:transport}
 d\widehat u(TC)=\mathcal V_{\widehat u},\qquad
 \mathcal V_{(x,L)}=\{(\xi,W_{(x,L)}\xi):\xi\in L\}.
 \end{equation}
 Moreover $b_\beta=q$ along the lift for a fixed tangent certificate.
\end{corollary}
\begin{proof}
 Negative defect is incompatible with Theorem B. A nonzero branch order costs at least three in \eqref{eq:integer-budget}, and any distinct preimage pair costs at least two. Thus neither is possible when $\delta_A<2$. The genus interval has length less than one, hence contains at most one integer. At zero defect for a fixed smooth tangent certificate the nonnegative integrals in \eqref{eq:tang-defect} vanish, so $\eta=W\xi$ everywhere by smoothness, and $b_\beta=q$ along the regular lift. The lift is immersed because $u$ is an embedding. This gives \eqref{eq:transport}. For the natural limiting certificate, use $\D_{\rm nat}$ from \eqref{eq:natural-defect}; its vanishing forces the angular energy to vanish, and hence gives the transport conclusion with $W=0$. A pointwise statement about $b_\beta$ is not part of this limiting equality case.
\end{proof}

An integral surface of the real rank-two distribution \eqref{eq:transport} is locally unique as an image through a given point, if it exists. Indeed, two local spanning vector fields are tangent to each such surface; the composition of their short flows parametrizes a neighborhood of the point by the inverse function theorem. This parametrization depends only on the fields and the initial point. The conclusion is local uniqueness of an integral surface, not its existence or Fredholm regularity.

\subsection{Compactness of tangent lifts}
Let $u_k$ be a sequence of closed connected simple curves representing $A$, with genus and branch orders initially unrestricted. The estimates above bound their genera and branch orders. Passing to a subsequence we may assume their genus is $h$ and their total branching order is $b$. For the tangent lifts, the energy for the closed taming form $\widehat\omega=\kappa\pi^*\omega+\Omega_0$ is
\[
 \int\widehat u_k^*\widehat\omega=\kappa\omega(A)+2h-2-b.
\]
Thus Gromov compactness applies to the fixed smooth compact target $(Z,\widehat J)$, cf. \cite{Gromov,IS}. The lifted homology classes may also be taken fixed. By Leray--Hirsch the real two-dimensional homology class of a lift is determined by its projected class $A$ and its $c_1(\mathcal S^*)$-degree $2h-2-b$ when the projective fibers have positive dimension. If $Z=X$ the projected class alone suffices. The torsion subgroup of integral homology is finite, so a further subsequence has fixed integral class. The same conclusion is valid for $\Omega'$ in place of $\Omega_0$ with positive vertical block.

Write the connected stable limit in terms of its normalized components. The directed condition is preserved by smooth convergence away from the nodes. On each of the $m\geq1$ components with nonconstant base projection $u_i$, its lift must be the canonical tangent lift of $u_i$: this follows from directedness on the regular set and then continuity across isolated critical points. The projections need not be simple. Let their genera, branching orders, and classes be $h_i,b_i,A_i$. The remaining nonconstant lifted components project to points and lie in projective fibers; denote their total degree with respect to $c_1(\mathcal O(1))$ by $d_{\rm v}$. Each nonconstant vertical component has strictly positive integral degree. All other components are constant lifted components. We have $\sum_i A_i=A$, and the arithmetic genus formula gives $h-\sum_i h_i\geq0$.

The Chern pairing is preserved by stable convergence. By Lemma~\ref{lem:lift}, its degree on the original lift is $2h-2-b$, and its degree on the stable limit is $\sum_i(2h_i-2-b_i)+d_{\rm v}$. Equating these expressions and rearranging, we obtain
\begin{equation}\label{eq:branch-conserve}
 b+d_{\rm v}=2(m-1)+2\Big(h-\sum_i h_i\Big)+\sum_i b_i.
\end{equation}
Adding the conserved pairing $\beta(A)=\sum_i\beta(A_i)$ to both expressions for the degree gives
\begin{equation}\label{eq:def-conserve}
 \D_\beta(u_k)=\sum_i\D_\beta(u_i)+d_{\rm v}.
\end{equation}
All terms on the right are nonnegative, by Theorem~\ref{thm:lower}, which does not require simplicity. The same computation with $\ell_\gamma$ in place of $\beta$ gives \eqref{eq:def-conserve} with $\D_{\rm nat}$ on both sides, by \eqref{eq:natural-defect}.

\begin{theorem}\label{thm:compact}
 Suppose $0\leq\delta_A<2$. Then any sequence of simple curves in $A$ has a smoothly convergent subsequence modulo reparametrization. Its limit is an unramified cover of an embedded curve. If $A$ is primitive the limit is embedded and represents a point of the original moduli space.
\end{theorem}
\begin{proof}
 By Corollary~\ref{cor:small}, the curves are embedded, so $b=0$, and all their genera equal the unique integer in the localization interval. In a stable limit of the tangent lifts, \eqref{eq:def-conserve} gives $d_{\rm v}\leq\D_\beta(u_k)\leq\delta_A<2$, with $\D_{\rm nat}$ in place of $\D_\beta$ in the natural limiting case. Since $d_{\rm v}$ is an integer, \eqref{eq:branch-conserve} implies $m=1$ and $h_1=h$. It also implies $b_1=d_{\rm v}\in\{0,1\}$.

 If the sole nonconstant base projection $u_1$ is simple, the same small-defect inequality in its class $A$ forces $b_1=0$. Otherwise factor $u_1=v\circ\varphi$ with $v$ simple and $\varphi$ a holomorphic branched covering of degree $d\geq2$. Its total branching satisfies
 \[
 b_1=R_\varphi+dB(v).
 \]
 Here $R_\varphi$ is the total ramification of $\varphi$ and is even by Riemann--Hurwitz. Hence $b_1<2$ again implies $b_1=0$, $R_\varphi=0$, and $B(v)=0$. In either case $d_{\rm v}=0$.

 The arithmetic genus formula now leaves only genus-zero constant components and a tree as dual graph. In an unmarked stable map with just one nonconstant component, no such nonempty constant tree is stable: a terminal vertex would be a constant rational component of valence one. Thus the stable limit has smooth domain and no bubbles, and the convergence is smooth up to reparametrization.

 It remains to check that the simple image of a nonsimple limit is embedded. For any class $C_0$ represented by a simple curve, $Q_\gamma(C_0,C_0)\geq0$ by \eqref{eq:ambient-pos} applied on its product domain; this holds for limiting classes as well. The defect satisfies the exact scaling law
 \begin{equation}\label{eq:scaling}
 \delta_{dC_0}=d\delta_{C_0}+d(d-1)Q_\gamma(C_0,C_0).
 \end{equation}
 Therefore $\delta_{C_0}\leq\delta_A/d<2$ for $C_0=[v]$. Corollary~\ref{cor:small} applies to $v$, so $v$ is embedded. For primitive $A$, a nontrivial covering would imply $A=d[v]$, impossible. This proves the theorem.
\end{proof}

For divisible classes, the unramified covering alternative must be retained in the compactness statement.

\section{The canonical compensation class}\label{sec:canonical}

\subsection{Minimization of the compensated trace}
We return to $Y=X\times X$ with the fixed geometric data of Section~\ref{sec:secant}, and write $m=\dim_\mathbb C Y$. For an admissible compensation set
\begin{equation}\label{eq:mass}
 \Mass(\Gamma)=\int_Y\Gamma\wedge\frac{\Omega^{m-1}}{(m-1)!}.
\end{equation}
For a sufficiently small fixed regularization parameter $\epsilon$, put $\Xi_{\Gamma,\epsilon}=2\pi\Theta_{\Gamma,\epsilon}$. By closedness and Stokes' theorem,
\begin{equation}\label{eq:trace}
 \Mass(\Gamma)=\int_Y\tr_\Omega(\Xi_{\Gamma,\epsilon}^{+})\,dV_G\geq0,
\end{equation}
where $+$ denotes the $\J$-invariant part. The trace of the semipositive form $\Xi_{\Gamma,\epsilon}^{+}$ controls its pointwise norm. The functional \eqref{eq:mass} is linear in the cohomology class.

We minimize \eqref{eq:mass} on the closure of the admissible cohomology classes, and then minimize the Hodge norm on the set of minimizers. Since admissibility controls only the $\J$-invariant part of a form, we first need a cohomological estimate.

\begin{lemma}\label{lem:coh-compact}
 On a closed almost Kähler manifold $(Y,\Omega,\J,G)$ of complex dimension $m\geq2$, let
 \[
 \mathcal K^- =\{k\in\Omega^2(Y):dk=0,\ k(\J\cdot,\J\cdot)=-k(\cdot,\cdot)\}.
 \]
 These forms are harmonic. Denote by $H_0$ the $L^2$-orthogonal complement of $\mathcal K^-$ in the space of harmonic two-forms. There is a constant $C$ such that for every smooth closed real two-form $\tau$,
 \begin{equation}\label{eq:coh-est}
 \|\Pi_{H_0}h([\tau])\|_{L^2}\leq C\|\tau^+\|_{L^1},
 \end{equation}
 where $h$ denotes the harmonic representative.
\end{lemma}
\begin{proof}
 The pointwise Hodge-star formula for a $\J$-anti-invariant two-form $k$ is $*k=k\wedge\Omega^{m-2}/(m-2)!$. Thus $dk=0$ implies $d*k=0$. Consider the operator $P=d|_{\Omega^-_\J}$ from anti-invariant two-forms to three-forms. For a nonzero real covector $\zeta$, its symbol is $\alpha\mapsto\zeta\wedge\alpha$. If this vanishes then $\alpha=\zeta\wedge\eta$. Put $e=\zeta^\sharp/|\zeta|$. Anti-invariance gives $\alpha(e,\J e)=0$ and $\alpha(e,w)=-\alpha(\J e,\J w)=0$ for $w$ orthogonal to $e,\J e$. It follows that $\alpha=0$. Hence $P^*P$ is elliptic with kernel $\mathcal K^-$.

 For $h_0\in H_0$, its anti-invariant part $h_0^-$ is orthogonal to $\ker P$. Elliptic Fredholm theory gives a smooth solution $v$ to $P^*Pv=h_0^-$. Set $\psi=Pv$. Since $d\tau^-=-d\tau^+$, integration by parts gives
 \begin{align*}
 \langle\tau,h_0\rangle_{L^2}
 &=\langle\tau^+,h_0^+\rangle+\langle\tau^-,P^*\psi\rangle\\
 &=\langle\tau^+,h_0^+-d^*\psi\rangle .
 \end{align*}
 The last expression is bounded by a constant times $\|\tau^+\|_{L^1}$. Apply this to a fixed basis of $H_0$ to obtain \eqref{eq:coh-est}, using Hodge orthogonality for closed forms.
\end{proof}

\begin{theorem}\label{thm:canonical}
 Let $\mathscr C=\overline{\{[\Gamma]:\Gamma\in\Ac\}}\subset H^2(Y;\mathbb R)$. The functional $\Mass$ attains its infimum on $\mathscr C$. Among the minimizing classes there is a unique class $c_X$ of least Hodge norm. Define
 \begin{equation}\label{eq:canonical}
 \gamma_X=c_X/(2\pi),\qquad
 Q_X(A,A')=\tfrac12\langle\gamma_X^2,A\times A'+A'\times A\rangle,
 \qquad\ell_X(A)=\langle\iota^*\gamma_X,A\rangle.
 \end{equation}
 Theorems A--C hold for $\gamma_X$ and any fixed tangent certificate, and for the natural tangent pairing $\ell_X$.
\end{theorem}
\begin{proof}
 Apply Lemma~\ref{lem:coh-compact} to the smooth closed forms $\Xi_{\Gamma,\epsilon}$, which represent $[\Gamma]$. By \eqref{eq:trace},
 \[
 \|\Pi_{H_0}h([\Gamma])\|_{L^2}\leq C'\Mass(\Gamma).
 \]
 Subtracting the $\mathcal K^-$ component of $h([\Gamma])$ from $\Gamma$ preserves all complex-line inequalities and $\Mass$, since this component is closed and vanishes on complex lines. We may thus take a minimizing sequence with harmonic classes in $H_0$. The estimate bounds this sequence in a finite-dimensional space, so its limit belongs to $\mathscr C$ and attains the infimum. The set of minimizers is a nonempty closed convex set. The Hodge norm squared has a unique minimum there, by coercivity and strict convexity. The inequalities and compactness statements pass to $\gamma_X$ by the limiting arguments following Theorem~\ref{thm:upper} and in \eqref{eq:diag-certificate}--\eqref{eq:natural-defect}.
\end{proof}

The class $\gamma_X$ depends on the fixed almost Kähler geometry (including the connection and the Hodge norm), on the displacement beyond its first jet, and on the cutoff and the choice of inner tube in Definition~\ref{def:admissible}. It does not depend on the radial regularization scale $\epsilon$, which does not enter the admissibility conditions or the minimizing functional. In contrast, the residual coincidence charges are independent of the local choices in Remark~\ref{rem:intrinsic-charge}. The minimization of $\Mass$ is independent of $A$ and need not minimize $U_\gamma(A)$ for an individual class. It therefore supplies no numerical comparison between $U_X(A)$ and the scalar area upper bound.

For the natural tangent pairing, \eqref{eq:intro-interval} and \eqref{eq:intro-delta} become
\begin{equation}\label{eq:canonical-interval}
 \begin{aligned}
 L_X(A)&=1-\tfrac12\ell_X(A),\\
 U_X(A)&=1+\tfrac12Q_X(A,A)-\ell_X(A),\\
 \delta_A&=Q_X(A,A)-\ell_X(A).
 \end{aligned}
\end{equation}
With an independent tangent certificate one has $\delta_A=Q_X(A,A)-2\ell_X(A)+\beta(A)$. The symmetric bilinear form $Q_X$ on $H_2(X;\mathbb R)$ is induced by a degree-four class on $X\times X$, and is defined even in dimensions without an ordinary scalar intersection pairing of curve classes.

\subsection{A dual interpretation}
The trace minimum admits a dual formulation using the measure description of positive structure cycles on $Y$ \cite{Sullivan}. For a unit complex direction $z=(y,[v])$, let $b(z)$ be the right-hand side of the compensation requirement $\Gamma(v,\J v)\geq b(z)$ in Definition~\ref{def:admissible}. Include both requirements at a common boundary. At the diagonal take all limits of the bounded right-hand sides. More formally take the compact closure $\mathscr K$ of the graph of these values in $\mathbb P_\J(TY)\times\mathbb R$. Write points as $(z,t)$, with $t$ the required compensation. Let a positive measure $\mu$ on $\mathscr K$ define a two-current by
\[
 T_\mu(\xi)=\int_{\mathscr K}\xi(v,\J v)\,d\mu(z,t).
\]
Put $B_\Omega=\PD[\Omega^{m-1}/(m-1)!]$. Then
\begin{equation}\label{eq:dual}
 \min_{c\in\mathscr C}\Mass(c)=\max_{\substack{\mu\geq0,\ \partial T_\mu=0\\ [T_\mu]=B_\Omega}}\int_{\mathscr K} t\,d\mu.
\end{equation}
To prove this, let $\mathscr L\subset C(\mathscr K)$ consist of the evaluation functions $e_\tau(z,t)=\tau(v,\J v)$ for smooth closed two-forms $\tau$. The linear functional $F(e_\tau)=\Mass(\tau)$ is well defined because the trace depends only on evaluation on complex lines. It is positive on nonnegative functions in $\mathscr L$, and $e_\Omega=1$. Define the finite sublinear functional $p(h)=\inf_{\ell\in\mathscr L,\ell\geq h}F(\ell)$ on $C(\mathscr K)$. It extends $F$ on $\mathscr L$. By the supporting-functional version of Hahn--Banach there is a linear functional dominated by $p$ and taking value $p(t)$ on $t$. It agrees with $F$ on $\mathscr L$ (use both signs) and is positive, since $p(-h)\leq0$ for $h\geq0$. The Riesz representation theorem gives a positive measure $\mu$. Its moments on all closed forms equal the pairings with $B_\Omega$; on exact forms they vanish. Hence the required current is closed and has the specified class. Conversely any such measure gives $\Mass(\Gamma)\geq\int t\,d\mu$ for every admissible $\Gamma$. This proves \eqref{eq:dual} with attainment of the maximum.

\subsection{Two-point interaction and the diagonal term}
Let $\Pcone\subset H_2(X;\mathbb R)$ denote the cone of classes of closed positive directed two-currents. Explicitly, a positive finite measure $\mu$ on $\mathbb P_J(TX)$ defines $T_\mu(\xi)=\int\xi(e,Je)\,d\mu(x,L)$ with $e$ a unit vector in $L$; require $T_\mu(d\lambda)=0$ for every one-form $\lambda$. The mass is $\omega([T_\mu])$. The mass-one section is compact by weak compactness of measures. In particular it contains the normalized classes of pseudoholomorphic curves.

For two such classes $A,A'$, represented by $\mu,\mu'$, the cohomological pairing for any admissible $\Gamma$ has the integral expression
\begin{equation}\label{eq:kernel}
 Q_\gamma(A,A')=\int k_{\Gamma,\epsilon}(x,L;y,L')\,d\mu(x,L)\,d\mu'(y,L'),
\end{equation}
where $k$ is the evaluation of $(\Theta_{\Gamma,\epsilon}^2+\sigma^*\Theta_{\Gamma,\epsilon}^2)/2$ on the product of the two unit complex bivectors, and $\sigma$ exchanges the factors of $Y$. The kernel is continuous and nonnegative. Closedness of the currents gives the cohomological evaluation by the product pairing. Passing to a limit shows that $Q_X(A,A')\geq0$ on $\Pcone\times\Pcone$.

For distinct simple curve images, apply Lemma~\ref{lem:resolution} at each coincidence on $C\times C'$, without division by a domain diagonal. Nonnegativity of the compensated square, followed by the same argument with the factors reversed, bounds the average of the two ordered sums of local charges by $Q_X(A,A')$. In particular, this bounds the number of distinct preimage pairs. The pairing can be positive even for disjoint images.

The diagonal functional is an independent piece of numerical data. For example, two cohomology classes of the form $\gamma_\pm=p_1^*a+p_2^*a\pm\eta$ with $\eta$ in the Künneth component $H^1(X)\otimes H^1(X)$ give the same pairing $Q$, since only the bidegree $(2,2)$ component of their squares pairs with a product of curve classes. Their diagonal restrictions are $2a\pm\iota^*\eta$, which can differ. Such mixed classes occur on a torus, and adding a sufficiently large common multiple of $\Omega$ to both gives admissible representatives. Thus the diagonal term must be retained in \eqref{eq:canonical-interval}.

\begin{proposition}\label{prop:gap}
 Put $V_X=\operatorname{im}(\Lambda^2H^1(X;\mathbb R)\xrightarrow{\smile}H^2(X;\mathbb R))$. There exists $c>0$, depending on the fixed secant construction, such that
 \begin{equation}\label{eq:gap}
 Q_X(A,A)\geq c\,\omega(A)^2\qquad(A\in\Pcone,\ A|_{V_X}=0).
 \end{equation}
 In particular, if $H^1(X;\mathbb R)=0$, there are no nonzero positive null classes. In this case for every finite $M$ there are only finitely many positive integral classes modulo torsion with $0\leq\delta_A\leq M$, for the natural tangent pairing or any fixed $\beta$.
\end{proposition}
\begin{proof}
 Write a normalized admissible class using the Künneth decomposition,
 \[
 \gamma=p_1^*a+p_2^*b+\sum_{i,j}c_{ij}\,p_1^*\alpha_i\wedge p_2^*\alpha_j,
 \]
 for a basis of $H^1(X;\mathbb R)$. The mixed contribution to $Q_\gamma(A,A)$ vanishes if $A|_{V_X}=0$, and then $Q_\gamma(A,A)=2a(A)b(A)$.

 To bound both factors uniformly, fix a small regularization scale. On the inner region where $f(t)$ is linear, \eqref{eq:coercive} contains a fixed positive multiple of $|B_+^D|^2$. Along the diagonal $B_+^D(v,w)=w-v$. Consequently, in a fixed neighborhood of the diagonal, $\Theta_{\Gamma,\epsilon}((v,0),(Jv,0))$ and the corresponding second-factor quantity are bounded below by a positive multiple of the squared norm of their nonzero entry. This bound is independent of $\Gamma$. Elsewhere the form is nonnegative on complex lines. Average the first-factor restrictions over the second variable using a fixed smooth positive probability volume, and similarly for the other factor. These averages are closed forms representing $a,b$ and they dominate $c_a\omega,c_b\omega$ on complex lines for uniform $c_a,c_b>0$. Thus $a(A)\geq c_a\omega(A)$, $b(A)\geq c_b\omega(A)$. Passing to the canonical class gives \eqref{eq:gap}.

 The compact mass-one section of $\Pcone$ bounds every linear homology pairing by a constant times $\omega(A)$. Hence $\delta_A\geq c\omega(A)^2-C\omega(A)$ when $H^1(X)=0$. A finite upper bound on the defect bounds the area, and positivity bounds the homological norm by area. A bounded subset of the integral homology lattice has only finitely many elements.
\end{proof}

\subsection{Full-support null classes and parallel geometry}
In this subsection the displacement is defined using the short affine exponential of $\nabla$, with the radial cutoff of Section~\ref{sec:secant}. Let $P_{g,J}$ be the complex vector space of global vector fields $V$ for which both $V$ and $JV$ are Levi--Civita parallel, with complex structure given by $J$. Write $r=\dim_\mathbb C P_{g,J}$. Define $\mathcal N^{\rm full}$ to be the set of $A\in\Pcone$ with $\omega(A)=1$ and $Q_X(A,A)=0$ which admit a positive directed cycle whose directional measure has projected support all of $X$.

For use in the proof, consider the flow $\phi_t$ of a field $V\in P_{g,J}$. Since $V$ and $JV$ are Levi--Civita parallel, $(\nabla^{g_X}_a\omega)(V,\cdot)=0$ for all $a$. The cyclic formula for $d\omega=0$ gives $\nabla^{g_X}_V\omega=0$; the same holds for $JV$. Their flows therefore preserve $g_X$, $\omega$ and $J$. The distribution spanned by the fields in $P_{g,J}$ and its orthogonal complement are both parallel and $J$-invariant. In local Riemannian product coordinates, the block of $J$ on the flat factor is constant, and the other block is independent of the flat coordinates by the invariance under translation. Thus the almost Kähler structure splits locally as a product. The formula for the Chern connection in Section~\ref{sec:secant} shows that it is the product of the flat connection and the Chern connection on the complementary factor. In particular,
\[
 \nabla V=0,\qquad T(V,\cdot)=0,\qquad R^\nabla(V,\cdot)=0.
\]
The flow preserves $\nabla$ by uniqueness of the Chern connection. Equivariance of the affine exponential gives $D(\phi_t x,\phi_t y)=d\phi_t D(x,y)$. A vector field $W$ transported by the flow has $[V,W]=0$, hence $\nabla_VW=\nabla_WV+T(V,W)=0$; the same identity holds along an individual orbit by local extension. Consequently $\nabla_{(V,V)}D=0$. The form $\theta(D)$ and its norm cutoff are invariant under simultaneous translation, and $\theta(D)$ vanishes on $(V,V)$. Cartan's formula now yields
\begin{equation}\label{eq:parallel-motion}
 \nabla_{(V,V)}D=0,\qquad \iota_{(V,V)}da=0,
\end{equation}
on their respective domains. These identities hold also with $JV$ in place of $V$.

\begin{theorem}\label{thm:null}
 If $r=0$ then $\mathcal N^{\rm full}=\varnothing$. If $r>0$, the map assigning to a complex line $\lambda\subset P_{g,J}$ the normalized class of the current directed by its evaluation line field on $X$ gives a homeomorphism
 \begin{equation}\label{eq:rank}
 \mathbb{CP}^{r-1}\simeq\mathcal N^{\rm full},\qquad
 \dim_\mathbb R\operatorname{span}\mathcal N^{\rm full}=r^2.
 \end{equation}
 In particular, in real dimension six, two distinct classes in $\mathcal N^{\rm full}$ imply $\nabla^{g_X}J=0$, and five linearly independent classes in $\mathcal N^{\rm full}$ imply that $X$ is a flat complex torus.
\end{theorem}
\begin{proof}
 Let $A\in\mathcal N^{\rm full}$ and fix a positive directional measure $\mu$ representing it and let $[\Gamma_j]/(2\pi)\to\gamma_X$ be admissible classes. The integrals in \eqref{eq:kernel} tend to zero. The lower bound \eqref{eq:coercive} in the linear region contains a fixed positive multiple of the Hermitian Gram form of $B_+^D$, and also the remaining $N_D$ and signed curvature terms. For any pair of directions in $\operatorname{supp}\mu$ at sufficiently close base points, the rank of the complex-linear map
 \begin{equation}\label{eq:Bplusrank}
 B_+^D:L_x\oplus L_y\longrightarrow T_xX
 \end{equation}
 must be at most one. Indeed, a rank-two value gives a strictly positive Hermitian determinant, bounded below independently of $j$ on a neighborhood of that pair. The product measure has positive mass there and the nonnegative kernel integral could not tend to zero. On the diagonal this map is $(v,w)\mapsto w-v$, so no two distinct complex lines at a point can occur in the support. Since $\mu$ has full projected support, we obtain a continuous complex line field $L$ on $X$: the support is compact and projects bijectively to $X$.

 For close distinct $x,y$ both factor restrictions of $B_+^D$ are invertible as maps of the full ambient tangent spaces, and on $L_x\oplus L_y$ they have one-dimensional complex image. Thus the map in \eqref{eq:Bplusrank} has rank exactly one. Its kernel must annihilate $B_-^D$ and the scalar Hermitian curvature $r_D$. Indeed, the Hermitian block of the compensated form dominates a fixed positive multiple of the Gram matrix of $B_+^D$; the difference is semipositive and on every vector bounds the remaining terms in \eqref{eq:coercive}. A positive value of one of those terms on the kernel would make the determinant strictly positive: in a basis diagonalizing the Gram matrix, the determinant is at least its nonzero eigenvalue times the second diagonal entry of the semipositive difference. This lower bound persists near the pair, by using the unit eigenvector of the smaller eigenvalue, which is continuous where the eigenvalues are separated. Since $0<f<1$ for the sufficiently small nonzero displacements in question, neither $N_D$ nor $|r_D|$ can have a nonzero value on the kernel. This argument uses only the uniform lower bounds, not convergence of the forms themselves.

 We record the requisite first-order affine-exponential calculation. Denote the torsion of $\nabla$ by $T$ and short-path parallel transport from $y$ to $x$ by $\tau_{yx}$. Variation of the affine geodesic from $x$ to $y$ gives
 \begin{equation}\label{eq:torsion-jet}
 \nabla_{(v,w)}D=\tau_{yx}w-v+\tfrac12 T(v+\tau_{yx}w,D)
 +O(|D|^2)(|v|+|w|).
 \end{equation}
 For verification, let $A$ denote the geodesic velocity and $B$ a variation field along the geodesic, parametrized on $[0,1]$, and work in a parallel frame. The identities $\nabla_sA=\nabla_tB-T(A,B)$ and $\nabla_t\nabla_sA=R(A,B)A$ give $B''=T(D,B')+O(|D|^2)(|B|+|B'|)$, with $B(0)=v$, $B(1)=\tau_{yx}w$. Smooth dependence and integration give $B'(0)=\tau_{yx}w-v-\tfrac12 T(D,\tau_{yx}w-v)+O(|D|^2)(|v|+|w|)$. Subtracting $T(D,v)$ yields \eqref{eq:torsion-jet}. For our Hermitian connection the mixed-type torsion vanishes; moreover $d\omega=0$ gives $\sum_{\rm cyc}\omega(T(a,b),c)=0$. On two inputs of type $(1,0)$ and one of type $(0,1)$ this says that the $(1,0)$-valued part of the torsion on the first two inputs is zero. Conjugation gives the other type. In real terms the torsion is complex anti-linear in each of its arguments. It follows from \eqref{eq:torsion-jet} that
 \begin{align}
 B_+^D(v,w)&=\tau_{yx}w-v+O(|D|^2)(|v|+|w|),\label{eq:plus}\\
 B_-^D(v,w)&=\tfrac12 T(v+\tau_{yx}w,D)+O(|D|^2)(|v|+|w|).\label{eq:minus}
 \end{align}
 Rank one in \eqref{eq:Bplusrank} and \eqref{eq:plus} imply $\operatorname{dist}(L_x,\tau_{yx}L_y)\leq C d(x,y)^2$ in the Grassmannian. Along any piecewise smooth path divide into segments of length at most $\ell/N$. The parallel-transport error from these estimates tends to zero as $N\to\infty$; the transports along short affine geodesic chords converge to transport along the path (by smoothness of the connection, or by the first-order expansion of transport in coordinates). Thus $L$ is a smooth $\nabla$-parallel line subbundle.

 Take $y=\exp_x^\nabla(th)$ for a fixed $h\in T_xX$, $t\downarrow0$, and choose a vector $(e,w_t)$ in the kernel in \eqref{eq:Bplusrank}, with $e\in L_x$ of unit length. Then $\tau_{yx}w_t=e+O(t^2)$ by \eqref{eq:plus}. Since $B_-^D(e,w_t)=0$, divide \eqref{eq:minus} by $t$ to get $T(e,h)=0$ for all $h$. The curvature term on the kernel vanishes as well. It depends only on the first-factor vector and $D$, so taking this limit gives $\im\langle h,R^\nabla(e,Je)h\rangle=0$ for all $h$. Skew-Hermitian polarization implies $R^\nabla(e,Je)=0$.

 The cyclic torsion identity now implies $T(TX,TX)\subset L^\perp$. The metric contorsion formula then shows $(\nabla-\nabla^{g_X})_a e=0$ whenever $e\in L$. Indeed each of its three torsion contractions either has one argument in $L$ or pairs torsion with an element of $L$. Consequently $L$ is Levi--Civita parallel, with its induced connection equal to the restriction of $\nabla$. Its leafwise sectional curvature is zero by the curvature vanishing just proved. A Levi--Civita parallel orthogonal splitting is locally a Riemannian product; hence the induced connection on this two-dimensional factor is flat also in the transverse directions.

 To eliminate possible flat monodromy, Proposition~\ref{prop:gap} gives two degree-one real cohomology classes whose cup product evaluates nontrivially on $A$. Choose harmonic one-form representatives. At least one restricts nontrivially to $L$, since $A$ is represented by a current directed by $L$. Projection onto the dual of $L$ commutes with the Hodge Laplacian on one-forms: the splitting is parallel and the Ricci endomorphism preserves it by the local product structure. The Ricci term on the flat factor is zero. The ordinary integrated Bochner formula for the projected harmonic form shows that it is parallel. Its metric dual gives a nonzero global parallel field in $L$; the complex rotation $J$ on an oriented rank-two Riemannian bundle is parallel on this factor. Therefore $L$ is generated by an element of $P_{g,J}$.

 Conversely, let $\mathcal K$ be the parallel, $\J$-invariant distribution generated by the simultaneous fields $(V,V)$ for $V\in P_{g,J}$. By \eqref{eq:parallel-motion} and the preceding product splitting, the simultaneous flows preserve the fixed secant construction. The covariant displacement derivative vanishes on $\mathcal K$; the curvature of $p_1^*TX$ annihilates this distribution in either of its two arguments. Thus in the inner tube $N_D(v)$ and $r_D(v)$ depend only on the component of $v$ in $\mathcal K^\perp$, because the orthogonal projection to this complement commutes with $\J$. Outside the inner tube the same statement holds for $da(v,\J v)$ by its vanishing contraction with $\mathcal K$. Thus the admissibility inequalities depend only on the $\mathcal K^\perp$-component, and their right-hand sides vanish on $\mathcal K$.

 Average an admissible form over the compact closure of the group generated by these simultaneous isometric flows; the average is closed, admissible and in the same cohomology class. For invariant forms the orthogonal projection to forms on $\mathcal K^\perp$ preserves closedness: using a parallel orthonormal frame $K_i$ of $\mathcal K$ with dual closed one-forms $\alpha_i$, the projection is the product of $1-\alpha_i\wedge\iota_{K_i}$, and $d\iota_{K_i}\Gamma=0$ on invariant closed forms. It preserves admissibility by the independence of the requirements just established. On $\mathcal K$, the complex-line evaluation of the original form is nonnegative, because the demand is zero there; therefore the projection cannot increase $\Mass$. It acts on cohomology as the orthogonal projection of harmonic representatives: wedge and contraction by parallel forms commute with the Hodge Laplacian, as can be checked on local Riemannian products, and the averaging group acts trivially on cohomology. This operation preserves $\mathscr C$ by continuity and does not increase the Hodge norm. The unique two-stage minimizer therefore has harmonic representative annihilating $\mathcal K$.

 Given a global parallel unit field $V$ and its parallel rotation $JV$, define the normalized current
 \[
 T_L(\xi)=\operatorname{Vol}(X)^{-1}\int_X\xi(V,JV)\,dV_{g_X}.
 \]
 It is closed by integration by parts, since both fields are divergence-free and commute. It is positive with full support and mass one. On $L_x\oplus L_y$ the harmonic representative of $\gamma_X$ annihilates the simultaneous two-dimensional subspace and hence its square vanishes. Thus $A_L=[T_L]\in\mathcal N^{\rm full}$.

 Finally all normalized closed currents directed by the same global parallel line have the same class. For a closed two-form $\xi$ average it over the compact closure of the commuting flows of $V,JV$. The averaged $\bar\xi$ represents the same class. By Cartan's formula its contraction $\bar\xi(V,JV)$ is constant on connected $X$. Every such normalized current has the same evaluation on $\xi$, proving the assertion. If $P_{g,J}\simeq\mathbb C^r$, the rank-one Hermitian projection associated with a complex line determines its canonical current linearly. Parallel real $(1,1)$-forms associated with all Hermitian matrices $H$ give evaluations $\tr(HP_L)$, so different lines give different classes. The rank-one Hermitian projections span the $r^2$-dimensional real space of Hermitian matrices; the evaluations also prove injectivity of this linear map on that space. The continuous map from its projective space of lines onto $\mathcal N^{\rm full}$ is therefore a homeomorphism, and \eqref{eq:rank} follows.

 In dimension six, two different lines imply $r\geq2$. Their real four-dimensional parallel complex subspace has an oriented two-dimensional parallel orthogonal complement, on which the compatible rotation is parallel. Thus $J$ is Levi--Civita parallel. Five independent classes force $r^2\geq5$ and hence $r=3$, giving a global parallel frame; the compact connected flat manifold with this frame is a translation quotient of $\mathbb C^3$.
\end{proof}

The full-support hypothesis was used to compare directions along arbitrary ambient paths. The theorem detects globally framed parallel complex lines, rather than flat factors of the universal cover with nontrivial holonomy. In contrast to quadratic nullity, zero genus defect for the natural certificate gives $Q_X(A,A)=\ell_X(A)=2-2h$; the quadratic value is positive in the genus-zero equality case.

\section{Primitive BPS genus localization}\label{sec:BPS}

We now take $\dim_\mathbb R X=6$. Let $A$ be primitive, with $\omega(A)>0$ and $c_1(TX)[A]=0$. Choose $J\in\mathcal J_{\rm emb}^*(X,\omega)$ in the notation of \cite[Definition~2.34]{DWCount}. This set of compatible structures is residual by \cite[Proposition~2.37(1)]{DWCount}. The Fredholm index of a simple unmarked curve in class $A$ is $2c_1(TX)[A]=0$, so every simple curve counted by \cite[Theorem~1.5(1)]{DWCount} is embedded and unobstructed. The identification of this signed count with $\BPS_{A,h}(X,\omega)$ for primitive Calabi--Yau classes is the one described in \cite[Appendix~C]{DWCount}, using Zinger's comparison theorem \cite[Theorem~1.2]{Zinger} and the degenerate contributions of Pandharipande \cite[\S2.3]{Pandharipande}. Theorem A then gives the following support bound.

\begin{corollary}\label{cor:BPS}
 Compute $\gamma_X,Q_X,\ell_X$ for such a fixed $J\in\mathcal J_{\rm emb}^*(X,\omega)$. For any tangent curvature certificate $\beta$, set
 \[
 h_{\min}=\max\{0,\lceil L_\beta(A)\rceil\},\qquad
 h_{\max}=\lfloor U_X(A)\rfloor .
 \]
 Then $\BPS_{A,h}=0$ outside the integral interval $[h_{\min},h_{\max}]$. In particular if the interval is empty, all the coefficients vanish. Otherwise the polynomial
 \[
 P_A(t)=\sum_{h\geq0}\BPS_{A,h}(X,\omega)t^h
 \]
 is either zero or of the form $t^{h_{\min}}R(t)$ with $\deg R\leq h_{\max}-h_{\min}\leq\lfloor\delta_A/2\rfloor$. For $0\leq\delta_A<2$ it is either zero or a monomial. The natural choice of tangent pairing is given by \eqref{eq:canonical-interval}.
\end{corollary}
\begin{proof}
 By Theorem A the moduli spaces at genera outside the interval are empty. The count identification gives the vanishing, and the remaining assertions follow by taking integer endpoints. Theorem~\ref{thm:canonical} allows the natural limiting tangent pairing.
\end{proof}

The area cutoff in \cite{Zhang} is uniform over primitive Calabi--Yau classes and over compatible structures in a suitable $C^1$-bounded family. Here the endpoints depend on the full class and the chosen counting structure. As noted in Section~\ref{sec:canonical}, the trace minimization alone does not compare the two upper bounds.

 For a class represented by a simple curve (in particular whenever any of the primitive BPS coefficients is nonzero), $\ell_X(A)\geq0$ by \eqref{eq:diag-certificate} and passage to the limit. Thus the natural lower endpoint $L_X(A)\leq1$ can exclude genus zero when $\ell_X(A)<2$, but cannot exclude genus one or higher. An independent tangent certificate may provide a lower endpoint strictly greater than one when $\beta(A)<0$; on any pseudoholomorphic representative this requires negative values of the curvature demand $q$ in some of its tangent directions. Primitivity enters through the signed-count identification, not through the geometric genus estimates.


\begin{thebibliography}{99}
\raggedright
\bibitem{BottTu} R. Bott and L. W. Tu, \emph{Differential Forms in Algebraic Topology}, Graduate Texts in Mathematics \textbf{82}, Springer, 1982.
\bibitem{Demailly} J.-P. Demailly, \emph{Algebraic criteria for Kobayashi hyperbolic projective varieties and jet differentials}, in Algebraic Geometry--Santa Cruz 1995, Proc. Sympos. Pure Math. \textbf{62}, Part 2, Amer. Math. Soc., 1997, 285--360.
\bibitem{DWCount} A. Doan and T. Walpuski, \emph{Counting embedded curves in symplectic $6$-manifolds}, Comment. Math. Helv. \textbf{98} (2023), 693--769. \href{https://doi.org/10.4171/CMH/556}{doi:10.4171/CMH/556}.
\bibitem{FengLiuWan} H. Feng, K. Liu and X. Wan, \emph{Chern forms of holomorphic Finsler vector bundles and some applications}, Internat. J. Math. \textbf{27} (2016), 1650030. \href{https://arxiv.org/abs/1507.01216}{arXiv:1507.01216}.
\bibitem{Gauduchon} P. Gauduchon, \emph{Hermitian connections and Dirac operators}, Boll. Un. Mat. Ital. B (7) \textbf{11} (1997), suppl., 257--288.
\bibitem{Gromov} M. Gromov, \emph{Pseudo holomorphic curves in symplectic manifolds}, Invent. Math. \textbf{82} (1985), 307--347.
\bibitem{IS} S. Ivashkovich and V. Shevchishin, \emph{Gromov compactness theorem for stable curves}, \href{https://arxiv.org/abs/math/9903047}{arXiv:math/9903047} (1999).
\bibitem{Kobayashi} S. Kobayashi, \emph{Negative vector bundles and complex Finsler structures}, Nagoya Math. J. \textbf{57} (1975), 153--166.
\bibitem{MS} D. McDuff and D. Salamon, \emph{$J$-holomorphic Curves and Symplectic Topology}, 2nd ed., American Mathematical Society Colloquium Publications \textbf{52}, American Mathematical Society, Providence, RI, 2012.
\bibitem{MW} M. J. Micallef and B. White, \emph{The structure of branch points in minimal surfaces and in pseudoholomorphic curves}, Ann. of Math. (2) \textbf{141} (1995), 35--85. \href{https://doi.org/10.2307/2118627}{doi:10.2307/2118627}.
\bibitem{Pandharipande} R. Pandharipande, \emph{Hodge integrals and degenerate contributions}, Comm. Math. Phys. \textbf{208} (1999), 489--506.
\bibitem{Sullivan} D. Sullivan, \emph{Cycles for the dynamical study of foliated manifolds and complex manifolds}, Invent. Math. \textbf{36} (1976), 225--255.
\bibitem{Wendl} C. Wendl, \emph{Lectures on Contact 3-Manifolds, Holomorphic Curves and Intersection Theory}, Cambridge Tracts in Mathematics \textbf{220}, Cambridge University Press, 2020. Appendix numbering in the preprint \href{https://arxiv.org/abs/1706.05540v2}{arXiv:1706.05540v2}.
\bibitem{Zhang} Z. Zhang, \emph{Area bounds for the genus and total curvature of simple pseudoholomorphic curves}, preprint, November 2026. \href{https://arxiv.org/abs/2611.39204}{arXiv:2611.39204}.
\bibitem{Zinger} A. Zinger, \emph{A comparison theorem for Gromov--Witten invariants in the symplectic category}, Adv. Math. \textbf{228} (2011), 535--574.
\end{thebibliography}
\end{document}